\documentclass[12pt,a4paper,reqno]{amsart}
\usepackage[margin=25mm,top=25mm,bottom=25mm,headheight=14pt,headsep=6mm,footskip=12mm]{geometry}
\usepackage[T1]{fontenc}
\usepackage{amsmath,amsthm,booktabs}
\usepackage{xcolor}
\usepackage{newtxtext,newtxmath,microtype,enumitem,needspace,etoolbox}
\usepackage[hidelinks,pdfauthor={Zhenhua Wang and Zhou Zhou},pdftitle={Increasing-cap policy iteration for time-inconsistent stopping},pdfsubject={Weak equilibria for multidimensional diffusions under decreasing impatience}]{hyperref}
\usepackage{bookmark}
\bookmarksetup{numbered,open,openlevel=1}
\allowdisplaybreaks[2]
\setlist[enumerate]{label=\textup{(\roman*)},leftmargin=2em,itemsep=3pt,topsep=4pt}

\newcommand{\E}{\mathbb E}
\newcommand{\pr}{\mathbb P}
\newcommand{\R}{\mathbb R}
\newcommand{\dd}{\,\mathrm d}
\newcommand{\one}{\mathbf 1}
\newcommand{\norm}[1]{\lVert#1\rVert_\infty}

\newcommand{\cT}{\mathcal T}
\newcommand{\cA}{\mathcal A}

\newcommand{\arx}[1]{\href{https://arxiv.org/abs/#1}{arXiv:#1}}
\newcommand{\doi}[1]{\href{https://doi.org/#1}{doi:#1}}
\numberwithin{equation}{section}
\newtheorem{theorem}{Theorem}[section]

\newtheorem{lemma}{Lemma}[section]
\theoremstyle{definition}
\newtheorem{definition}{Definition}[section]
\newtheorem{assumption}{Assumption}[section]
\newtheorem{algorithm}{Algorithm}[section]

\newtheorem{remark}{Remark}[section]

\AtBeginEnvironment{theorem}{\Needspace{5\baselineskip}}
\AtBeginEnvironment{lemma}{\Needspace{4\baselineskip}}
\AtBeginEnvironment{prop}{\Needspace{6\baselineskip}}
\AtBeginEnvironment{proof}{\Needspace{3\baselineskip}}
\AtBeginEnvironment{icpiremark}{\Needspace{5\baselineskip}}
\makeatletter
\patchcmd{\@maketitle}{\global\topskip42\p@}{\global\topskip24\p@}{}{}
\patchcmd{\@maketitle}{\dimen@34\p@}{\dimen@22\p@}{}{}
\renewcommand{\@settitle}{%
  \begin{center}\Large\bfseries\@title\par\end{center}}
\makeatother
\title{Increasing-cap policy iteration for time-inconsistent stopping}
\author{Zhenhua Wang}
\address{Zhongtai Securities Institute for Financial Studies, Shandong University, Jinan, China}
\email{zhenhuaw@sdu.edu.cn}

\author{Zhou Zhou}
\address{School of Mathematics and Statistics,
The University of Sydney, Sydney, NSW 2006, Australia}
\email{zhou.zhou@sydney.edu.au}
\begin{document}
\begin{abstract}
We study a time-inconsistent stopping problem for a multidimensional diffusion under non-exponential discounting. We assume that the reward function is nonnegative and that the discount function exhibits decreasing impatience. We propose an increasing-cap policy iteration algorithm that combines pure and randomized stopping times. We establish the monotonicity and convergence of the algorithm and show that the limiting policy constitutes a weak equilibrium of the original stopping problem. As a byproduct, we obtain a constructive proof of the existence of weak equilibria.
\end{abstract}


\date{\today}


\maketitle
\flushbottom
\setlength{\abovedisplayskip}{7pt plus 2pt minus 2pt}
\setlength{\belowdisplayskip}{\abovedisplayskip}
\setlength{\abovedisplayshortskip}{0pt plus 2pt}
\setlength{\belowdisplayshortskip}{3pt plus 2pt minus 2pt}

\section{Introduction}\label{intro}

Under non-exponential discounting, a stopping strategy that is optimal today may no longer be optimal from the perspective of a future self. In the absence of commitment, one seeks an equilibrium strategy under which each self is willing to follow the prescribed rule, given that future selves will do so \cite{HNH,CL18,BZZ}. In continuous time, a commonly adopted notion of equilibrium imposes a first-order condition on the gain from delaying exercise within the stopping region. This notion is referred to as a weak equilibrium in \cite{BZZ,BWZ}. The existing literature on weak equilibria for time-inconsistent stopping problems has largely focused on infinite-horizon one-dimensional diffusions \cite{BWZ,CL18}. For multidimensional diffusions, establishing the existence of weak equilibria and developing convergent algorithms for their construction remain open problems, largely due to the potentially complex geometry of stopping regions in higher dimensions.

In this paper, we focus on a finite-horizon time-inconsistent stopping
problem under non-exponential discounting in a multidimensional diffusion
setting. We assume that the reward function is nonnegative and that the
discount function satisfies the decreasing impatience property. We propose an
increasing-cap policy iteration (ICPI) algorithm that combines pure and
randomized stopping times in each iteration. At the $n$-th iteration,
the intensity of randomized stopping is capped by $K_n$, where
$(K_n)_{n\geq1}$ is a nondecreasing sequence satisfying a certain growth condition.
We show in Theorem~\ref{direct} that the ICPI algorithm is monotone
and convergent and that the limiting strategy constitutes a weak
equilibrium of the original time-inconsistent stopping problem. As a byproduct,
we establish the existence of weak equilibria in the
multidimensional diffusion setting.

Our work makes a significant contribution to the literature on time-inconsistent stopping. To the best of our knowledge, we provide the first general existence result for pure weak equilibria in time-inconsistent stopping problems under non-exponential discounting, as well as the first convergent algorithm for their construction in the multidimensional diffusion setting. An important feature of our approach is that it requires neither prior knowledge of the geometry of the stopping region nor any smoothness assumption on its boundary. This is particularly advantageous in higher dimensions, where the structure and regularity of stopping regions can be difficult to establish.

Our work also contributes to the broader literature on time-inconsistent stochastic control by demonstrating how a sequence of bounded intensity controls can be used to construct an equilibrium for a stopping problem in which immediate exercise is permitted. In particular, our construction preserves the monotonicity of policy iteration despite time inconsistency and the progressive relaxation of the intensity constraint.

\subsection{Related literature}
Time-inconsistent stopping has attracted considerable attention in recent years. We refer to \cite{BWZstab,BWZtree,BZZ,CL18,CL20,DZ,HNH,HZ19,HZ20,TWZ,YY} and the references therein. Several studies have developed iterative methods for constructing equilibria. In \cite{HNH}, mild equilibria are constructed by iterating a best-response operator under decreasing impatience. An iterative construction and a verification theorem for time-inconsistent stopping problems are provided in \cite{CL18}. For continuous-time Markov chains under log-subadditive discounting, the iterative method proposed in \cite{BZZ} yields an optimal mild equilibrium that is also optimal among both weak and strong equilibria. In the finite-horizon setting, an iterative method for constructing almost strong equilibria for continuous-time Markov chains is developed in \cite{Zhou24}.

Another strand of the literature explores the use of randomized stopping strategies in time-inconsistent stopping problems. In \cite{CL20}, the agent is allowed to choose the intensity of a Cox process. A mixed equilibrium is constructed using local time in \cite{BCL}. For time-inconsistent mean-field stopping problems, a relaxed equilibrium is obtained via vanishing entropy regularization in \cite{YY}. In \cite{DZ}, entropy-regularized stopping intensities are introduced for mean--variance stopping problems, and the existence of solutions to the regularized system is established for short time horizons.

Numerical approximation and reinforcement learning for time-inconsistent stopping problems have also received increasing attention. For one-dimensional diffusions, \cite{BWZstab,BWZtree} establish the potential instability of optimal mild equilibrium values under model perturbations and recover convergence of binomial-tree approximations by considering \(\varepsilon\)-equilibria. For diffusion models with a fixed cap on the stopping intensity, \cite{Student} develops a monotone policy iteration algorithm for reinforcement learning and shows that the limiting strategy constitutes an equilibrium of the corresponding fixed-cap stopping problem. In \cite{LuoYu}, local \(W^{2,1}_p\) convergence of penalized PDE solutions to a solution of the variational inequality associated with time-inconsistent stopping is established.

Our recent work \cite{WZ} develops an ICPI algorithm for time-consistent stopping, which also progressively increases the cap on the stopping intensity. While the algorithm in \cite{WZ} involves only randomized stopping times at each iteration, the present algorithm combines both pure and randomized stopping times. This distinction is crucial for preserving the monotonicity of the iteration, which may otherwise fail due to the time inconsistency induced by non-exponential discounting.

The remainder of the paper is organized as follows. Section~\ref{model} introduces the model and the ICPI algorithm and states the main result. Section~\ref{proofs} is devoted to the proof of Theorem~\ref{direct}.

\subsection{Notation}
We write $\R_+=[0,\infty)$. We denote the Euclidean norm of a vector
by $|\cdot|$, the Frobenius norm of a matrix by $\|\cdot\|$, and the
supremum norm of a function by $\|\cdot\|_\infty$.
Fix $T\in(0,\infty)$. Set $E_T:=[0,T]\times\R^d$ and $E_{T-}:=[0,T)\times\R^d$.

\section{Model setup and main result}\label{model}

Let \((\Omega,\mathcal F,\mathbb F,\mathbb P)\) be a filtered probability space supporting an \(m\)-dimensional Brownian motion \(B\), where \(\mathbb F=(\mathcal F_s)_{0\le s\le T}\) is the filtration generated by \(B\) and satisfies the usual conditions. Let $X=(X_s)_{0\le s\le T}$ be the state process taking values in $\R^d$ and satisfying
\begin{equation}\label{sde}
 \mathrm d X_s=\mu(s,X_s)\dd s+\sigma(s,X_s)\dd B_s,\qquad
 0\le s\le T,
\end{equation}
where $\mu:E_T\to\R^d$ and $\sigma:E_T\to\R^{d\times m}$. Let $f:E_T\to\R_+$ be a reward function, which is assumed to be bounded and continuous. Let $\delta:[0,T]\to[0,1]$ be a discount function. We make the following assumptions.

\needspace{5\baselineskip}
\begin{assumption}\label{ass}\leavevmode
\begin{enumerate}
\item $\mu$ and $\sigma$ are bounded and continuous, and there exists a constant $L\in\R_+$ such that
\[
 |\mu(s,x)-\mu(s,y)|+\|\sigma(s,x)-\sigma(s,y)\|\le L|x-y|,\quad\forall\, s\in[0,T],\ x,y\in\R^d.
\]
\item The transition probabilities of $X$ have densities $p(t,x;s,y)$ with respect to Lebesgue measure on $\R^d$, jointly continuous in $(t,x,s,y)$ for $0\le t<s\le T$.
\item The discount function $\delta:[0,T]\to(0,\infty)$ is non-constant, continuously differentiable and nonincreasing, with $\delta(0)=1$. Moreover, it satisfies the \emph{decreasing impatience} property, i.e., for fixed $h\in(0,T)$, the map $u\mapsto\delta(u+h)/\delta(u)$ is nondecreasing for $u\in[0,T-h]$.
\end{enumerate}
\end{assumption}

\begin{remark}
Under Assumption 2.1(i), a sufficient condition for Assumption 2.1(ii) is the uniform ellipticity of \(a:=\sigma\sigma^\top\), i.e., there exists a constant \(\lambda>0\) such that
\[
\xi^\top a(t,x)\xi\geq\lambda|\xi|^2,
\qquad \forall\,(t,x,\xi)\in[0,T]\times\mathbb R^d\times\mathbb R^d.
\]
Under this condition, the existence of a jointly continuous transition density follows from classical heat kernel estimates (see, e.g., \cite[Theorems~1.1 and~1.3]{CHXZ}). Let us point out that uniform ellipticity is not required in this paper, and our results apply to degenerate diffusions satisfying Assumption 2.1(ii).
\end{remark}

\begin{remark}
Many commonly used nonexponential discount functions in the literature exhibit decreasing impatience, including hyperbolic discounting, generalized hyperbolic discounting, and pseudo-exponential discounting;
see \cite[Remark~3.1]{HZ19} and the references therein. More generally, any non-constant weighted discount function of the form
\[
\delta(t)=\int_{[0,\infty)}e^{-rt}\,\pi(\mathrm dr),
\]
where \(\pi\) is a probability measure on \([0,\infty)\) with finite first moment, satisfies Assumption \ref{ass}(iii). 
\end{remark}

Under Assumption~\ref{ass}(i), \eqref{sde} admits a unique strong solution that satisfies the strong Markov property. We write $\pr_{t,x}$ for the conditional law given $X_t=x$, and $\E_{t,x}$ for the corresponding conditional expectation. Let $\mathcal{T}_{t,T}$ be the set of stopping times taking values in $[t,T]$, and set $\mathcal{T}:=\cT_{0,T}$. The objective of the agent at $(t,x)$ is to maximize
\begin{equation}\label{calpay}
J(t,x;\theta)=\E_{t,x}\big[\delta(\theta-t)f(\theta,X_\theta)\big],
 \qquad \theta\in\mathcal T_{t,T}.
\end{equation}
Due to non-exponential discounting, the problem \eqref{calpay} is time-inconsistent, and we look for equilibrium strategies. To this end, we first define admissible stopping policies as follows.

\begin{definition}\label{admiss}
An admissible (Markov) stopping policy is specified by a closed set $A\subseteq E_T$ with $A_T=\R^d$, where $A_s=\{y:(s,y)\in A\}$. Denote by $\cA$ the set of admissible stopping policies.
\end{definition}
For $A\in\cA$ and $\sigma\in\mathcal{T}_{t,T}$, set
\[
 \tau_{\sigma,A}:=\inf\{s\geq\sigma:(s,X_s)\in A\}.
\]
Following \cite{BZZ}, we define equilibrium strategies as follows.

\begin{definition}\label{equilibria}
An admissible stopping policy $A\in\cA$ is called a (weak) equilibrium if, for any $(t,x)\in E_{T-}$,
\begin{equation}\label{weak}
 \begin{cases}
f(t,x)\leq J(t,x;\tau_{t,A}), &(t,x)\notin A,\\
 \displaystyle\limsup_{h\downarrow0}\frac{J\left(t,x;\tau_{t+h,A}\right)-J(t,x;\tau_{t,A})}{h}\le0, &(t,x)\in A.
 \end{cases}
\end{equation}
\end{definition}

We will propose an increasing-cap policy iteration (ICPI) algorithm to construct an equilibrium. In preparation, fix $\rho\in\R$ and denote by $r(u):=-\frac{\delta'(u)}{\delta(u)}$ the instantaneous discount rate. Define
\begin{equation}\label{e8}
 k(u):=\delta(u)(\rho-r(u))=\delta'(u)+\rho\delta(u).
\end{equation}
For $A\in\cA$, set
\[
 H_A(t,x):=\E_{t,x}[k(\tau_{t,A}-t)f(\tau_{t,A},X_{\tau_{t,A}})].
\]
Here $k$ captures the discrepancy between the original
discounting and exponential discounting at rate $\rho$,
and $H_A$ serves as a compensating running reward under
the stopping policy $A$.
The function $H_A$ will account for the difference between $\delta$ and exponential discounting at rate $\rho$. The following result plays a key role in the development of our ICPI algorithm.
\begin{lemma}\label{policy}
For $A\in\cA$, we have that
\begin{equation}\label{identity}
v_A(t,x):=J(t,x;\tau_{t,A})=\E_{t,x}\!\left[e^{-\rho(\tau_{t,A}-t)}f(\tau_{t,A},X_{\tau_{t,A}})
              +\int_t^{\tau_{t,A}}e^{-\rho (s-t)}H_A(s,X_s)\dd s\right].
\end{equation}
\end{lemma}
\begin{proof}
Without loss of generality (w.l.o.g.), we show the result for $t=0$. Since $\frac{d}{ds}[e^{-\rho s}\delta(u-s)]=-e^{-\rho s}k(u-s)$, we have that
\begin{equation}\label{res}
 \delta(u)=e^{-\rho b}\delta(u-b)+\int_0^b e^{-\rho s}k(u-s)\dd s,\quad 0\le b\le u\le T.
\end{equation}
Write $\tau=\tau_{0,A}$. By \eqref{res},
\[
 \delta(\tau)f(\tau,X_\tau)=e^{-\rho\tau} f(\tau,X_\tau)
   +\int_0^\tau e^{-\rho s} k(\tau-s)f(\tau,X_\tau)\dd s .
\]
Set $Y_s=k(\tau-s)f(\tau,X_\tau)$ for $s<\tau$ and $Y_s=0$ otherwise. Then
\begin{align*}
 \E_{0,x}\!\left[\int_0^\tau e^{-\rho s}k(\tau-s) f(\tau,X_\tau)\dd s\right]&=\int_0^T e^{-\rho s}\E_{0,x}\!\left[\E_{0,x}[Y_s\mid\mathcal{F}_s]\right]\dd s\\
 &=\E_{0,x}\!\left[\int_0^\tau e^{-\rho s}H_A(s,X_s)\dd s\right].
\end{align*}
\end{proof}

We are ready to introduce the ICPI algorithm.

\begin{algorithm}[Increasing-cap policy iteration]\label{scheme}
Fix $\rho\ge -\delta'(0)>0$ and a sequence $0<K_1\le K_2\le\cdots$ with $K_n\to\infty$. Initialize
\[
 W_0=0,\qquad S_0=E_T,\qquad \tau_{t,0}=t,\qquad v_0=f,\qquad H_0=k(0)f .
\]
For $n=1,2,\ldots$, given $(S_{n-1},H_{n-1})$, perform the following steps.
\begin{enumerate}[label=\textbf{\arabic*.},leftmargin=1.6em]
\item \textbf{Set the intensity and discounting.} For $(t,x)\in E_T$ and $s\in[t,T]$, put
\begin{equation*}
 a_n(t,x):=K_n\one_{S_{n-1}}(t,x),\qquad
 M_n(s;t):=\exp\!\left(-\rho (s-t)-\int_t^s a_n(u,X_u)\dd u\right).
\end{equation*}
\item \textbf{Evaluate the policy.} Compute, at every $(t,x)\in E_T$,
\begin{equation}\label{evaluation}
\begin{aligned}
 W_n(t,x):=\E_{t,x}\!\bigg[&
 \int_t^T M_n(s;t)\big[H_{n-1}(s,X_s)+a_n(s,X_s)f(s,X_s)\big]\dd s+M_n(T;t)f(T,X_T)\bigg].
\end{aligned}
\end{equation}
\item \textbf{Update the region.} Let
\begin{equation*}
 S_n:=\{(t,x)\in E_T:W_n(t,x)\le f(t,x)\},\qquad \tau_{t,n}:=\tau_{t,S_n}.
\end{equation*}
\needspace{4\baselineskip}
\item \textbf{Update the payoff and running reward.} Set
\[
 v_n(t,x):=\E_{t,x}[\delta(\tau_{t,n}-t)f(\tau_{t,n},X_{\tau_{t,n}})],\qquad
 H_n(t,x):=H_{S_n}(t,x)=\E_{t,x}[k(\tau_{t,n}-t)f(\tau_{t,n},X_{\tau_{t,n}})].
\]
Use $(S_n,H_n)$ at the next step with cap $K_{n+1}$.
\end{enumerate}
The limiting policy is
$$S=\bigcap_{n\ge1}S_n.$$
\end{algorithm}

Note that in \eqref{evaluation} both $a_n$ and $H_{n-1}$ are determined by $S_{n-1}$. The auxiliary value $W_n$ determines $S_n$, while $v_n$ is the payoff with stopping region $S_n$ under the original discounting. Below is the main result of this paper.

\begin{theorem}\label{direct}
Suppose Assumption~\ref{ass} holds and let $(W_n,S_n,\tau_{t,n},v_n,H_n)_{n\ge1}$ be generated by Algorithm~\ref{scheme}. Then 
\begin{enumerate}
\item $S_n\in\cA$ decreases to $S\in\cA$, and we have $v_S\ge f$ and $S=\{v_S=f\}$. Moreover,
\[
 W_n\uparrow v_S,\qquad v_n\uparrow v_S,\qquad H_n\uparrow H_S,\qquad \tau_{t,n}\uparrow\tau_{t,S} .
\]
 \item If $\sum_{n=1}^\infty\frac1{K_n}=\infty$,
then $S$ is a weak equilibrium.
\end{enumerate}
\end{theorem}


\Needspace{5\baselineskip}
\subsection{Explanation of the ICPI algorithm}\label{details}

\begin{remark}[\bf Choice of the auxiliary rate]\label{rmkrho}
The representation \eqref{identity} holds for any $\rho\in\mathbb R$. We require $\rho\ge-\delta'(0)=r(0)$ for the ICPI algorithm to compare the running rewards of successive policies.

More specifically, Assumption~\ref{ass}(iii) implies
\begin{equation*}
 \delta(u+v)\ge\delta(u)\delta(v),\quad \text{for all }u,v\ge0 \text{ and } u+v\le T .
\end{equation*}
This, together with \eqref{e8}, yields
\begin{equation}\label{kernel}
 0\le k\le\rho,\qquad k(u+v)\ge k(u)\delta(v), \;\;\forall\,u,v\geq 0, \qquad
 \norm k\int_0^T e^{-\rho s}\dd s\le1-e^{-\rho T}<1,.
\end{equation}
Notice that the condition $\rho\ge-\delta'(0)$ is necessary and sufficient for the above three inequalities, which are crucial in establishing the monotonicity of the iteration in Lemma \ref{mono}.
\end{remark}

\begin{remark}[\bf Mixture of pure and randomized stopping]\label{rmktimes}
Two stopping times enter \eqref{evaluation}, both determined by $S_{n-1}$. The first entry time $\tau_{t,n-1}$ determines $H_{n-1}(t,x)$. At a later date $s$, the term $H_{n-1}(s,X_s)$ uses the first entry from $s$ onward, with the discount kernel evaluated at $\tau_{s,n-1}-s$.

For the randomized stopping time, let $\mathcal E$ be an exponential random variable of mean one, independent of the state process, on a product extension of the probability space. We retain the notation $\pr_{t,x}$ and $\E_{t,x}$ on this extension. For a bounded nonnegative Borel intensity $\lambda$, set
\begin{equation}\label{e9}
 R^\lambda(s;t)=\exp\!\left(-\int_t^s\lambda(u,X_u)\dd u\right),\qquad
 \eta_t^\lambda=\inf\left\{s\in[t,T]:\int_t^s\lambda(u,X_u)\dd u\ge\mathcal E\right\}\wedge T ,
\end{equation}
where $\inf\varnothing=\infty$. The time $\eta_t^\lambda$ is a stopping time for the state filtration enlarged at $t$ by $\mathcal E$. Let $\eta_{t,n}=\eta_t^{a_n}$. Then $M_n(s;t)=e^{-\rho(s-t)}R^{a_n}(s;t)$, and conditioning on the state path gives
\begin{equation}\label{clock}
 W_n(t,x)=\E_{t,x}\!\left[\int_t^{\eta_{t,n}}e^{-\rho (s-t)}H_{n-1}(s,X_s)\dd s+
                       e^{-\rho(\eta_{t,n}-t)}f(\eta_{t,n},X_{\eta_{t,n}})\right].
\end{equation}
The identity \eqref{identity} for $A=S_{n-1}$ uses $\tau_{t,n-1}$ in both places. In contrast, in \eqref{clock}, $\eta_{t,n}$ determines the upper integration limit and the exercise payment, while $H_{n-1}$ still comes from the pure policy. 

The use of both pure and randomized stopping times in the policy evaluation is motivated by the need to preserve the monotonicity of the iteration as the intensity cap increases. In particular, the nesting of the stopping regions ensures that the associated pure stopping times are nondecreasing. The corresponding randomized stopping times, however, need not be nondecreasing, since a higher intensity cap may lead to earlier exercise. The following remark explains how this distinction enters the proof of monotonicity.
\end{remark}

\begin{remark}[\bf Monotonicity under an increasing cap]\label{rmkwhy}
As shown in the proof of Lemma~\ref{mono}, for $n\ge2$,
the difference between two successive evaluations admits
the following representation
\[
\begin{aligned}
W_n(t,x)-W_{n-1}(t,x)=\E_{t,x}\!\int_t^T M_n(s;t)
\big[H_{n-1}-H_{n-2}
+(a_n-a_{n-1})(f-W_{n-1})\big](s,X_s)\dd s.
\end{aligned}
\]
Here, $H_{n-1}-H_{n-2}$ accounts for the change in the running
reward, while $(a_n-a_{n-1})(f-W_{n-1})$ captures the effect
of the change in the stopping intensity. By construction,
\[
 a_n(t,x)\in\arg\max_{0\le b\le K_n}
 b(f-W_{n-1})(t,x),
\]
and consequently
\[
 (a_n-a_{n-1})(f-W_{n-1})\ge0.
\]
Thus, if $H_{n-1}\ge H_{n-2}$, then $W_n\ge W_{n-1}$ and hence
$S_n\subseteq S_{n-1}$.

To carry the induction forward, it remains to establish
$H_n\ge H_{n-1}$. This is where the use of pure stopping times
in the definition of $H_n$ plays a crucial role. Indeed,
$S_n\subseteq S_{n-1}$ implies
$\tau_{t,n}\ge\tau_{t,n-1}$. By the second inequality in
\eqref{kernel} and the strong Markov property at $\tau_{t,n-1}$,
we can obtain
\[
 H_n(t,x)-H_{n-1}(t,x)\ge
 \E_{t,x}\!\left[k(\tau_{t,n-1}-t)
 (v_n-f)(\tau_{t,n-1},X_{\tau_{t,n-1}})\right].
\]
Since $k\ge0$, it suffices to show that $v_n\ge f$.
As shown in Lemma~\ref{mono}, the third inequality in
\eqref{kernel} allows us to establish $v_n\ge f$ and
$H_n\ge H_{n-1}$ simultaneously, hence closing the induction.
\end{remark}

\begin{remark}[\bf Policy iteration with a fixed intensity cap]\label{rmkfixed}
When the intensity cap is fixed, a monotone policy iteration
algorithm can be constructed using randomized stopping times
alone.

To wit, fix $K>0$. Recall the definition of $\eta_t^\lambda$ in \eqref{e9}. Define
\[
 U^\lambda(t,x)
 :=\E_{t,x}\!\left[
 \delta(\eta_t^\lambda-t)
 f(\eta_t^\lambda,X_{\eta_t^\lambda})\right].
\]
Consider the following policy iteration algorithm.
Initialize $\lambda_0\equiv K$. For $j\ge0$, given $\lambda_j$,
perform the following two steps.
\begin{enumerate}
\item \textbf{Policy evaluation.} Compute $U_j:=U^{\lambda_j}$.
\item \textbf{Policy improvement.} Update the intensity by
\begin{equation*}
 \lambda_{j+1}(t,x)
 :=K\one_{\{U_j(t,x)\le f(t,x)\}},
 \qquad (t,x)\in E_T.
\end{equation*}
\end{enumerate}

Under Assumption~\ref{ass}, we can show that the above algorithm yields
pointwise convergence on $E_T$:
\[
 \lambda_j\downarrow\lambda^K,\qquad
 U_j\uparrow U^{\lambda^K},
\]
where the limiting intensity satisfies the fixed-point relation
\[
 \lambda^K=K\one_{\{U^{\lambda^K}\le f\}}.
\]
Moreover, $\lambda^K$ is an equilibrium among randomized
stopping policies with intensities bounded by $K$. We refer to \cite{Student} for more details.

The key observation is that, with a fixed cap and the maximal
initial intensity, the policy improvement step can only reduce
the intensity from $K$ to zero. Consequently, when constructed
using the same exponential random variable, the associated
randomized stopping times are nondecreasing. In contrast, when the intensity cap increases, this ordering
may fail, as illustrated in Remark~\ref{rmktimes}. In particular,
the equilibrium payoff $U^{\lambda^K}$ need not be
nondecreasing in $K$.
\end{remark}

\section{Proof of Theorem \ref{direct}}\label{proofs}
\setlength{\abovedisplayskip}{6pt plus 2pt minus 2pt}
\setlength{\belowdisplayskip}{\abovedisplayskip}

We impose Assumption \ref{ass} throughout this section. Set $z=(t,x)\in E_T$ and $Z_s:=(s,X_s)$ for $t\le s\le T$. 
%
%
For a bounded Borel function $b$ on $E_T$, define
\[
 M^b(s;t):=\exp\!\left(-\rho(s-t)-\int_t^s b(Z_u)\dd u\right),\qquad t\le s\le T .
\]
In particular, $M^{a_n}(s;t)=M_n(s;t)$.

\begin{lemma}\label{linear}
For every $n\ge1$, $W_n$ is continuous and $S_n$ is admissible. Moreover, $0\le W_n\le M:=\norm f(1+\norm k/\rho)$. For every stopping time $\sigma\in\cT_{t,T}$,
\begin{equation}\label{evalb}
 \begin{aligned}
 W_n(z)&=\E_{t,x}\!\left[M^b(\sigma;t) W_n(Z_\sigma)+\int_t^\sigma M^b(s;t)
                  \big(H_{n-1}+a_nf+(b-a_n)W_n\big)(Z_s)\dd s\right].
 \end{aligned}
\end{equation}
In particular, taking $b=0$ gives
\begin{align}
 W_n(z)&=\E_{t,x}\!\left[e^{-\rho(\sigma-t)}W_n(Z_\sigma)
  +\int_t^\sigma e^{-\rho(s-t)}
   \big(H_{n-1}+a_n(f-W_n)\big)(Z_s)\dd s\right].\label{eval}
\end{align}
\end{lemma}
\begin{proof}
We show this by induction. Obviously, the result holds for $m=0$. Assume it holds for $m=n-1$. Consider the case $m=n$. Notice that
\[
\frac{d}{ds}M_n(s;t)
=-\big(\rho+a_n(Z_s)\big)M_n(s;t).
\]
This implies
\[
\begin{aligned}
\int_t^T M_n(s;t)a_n(Z_s)\,ds+M_n(T;t)=1-\rho\int_t^T M_n(s;t)\,ds
\le 1.
\end{aligned}
\]
As a result,
\[
\begin{aligned}
0\le W_n(t,x)
&\le \|k\|_\infty\|f\|_\infty
\mathbb E_{t,x}\left[\int_t^T M_n(s;t)\,ds\right]\\
&\quad{}+\|f\|_\infty\mathbb E_{t,x}\left[
\int_t^T M_n(s;t)a_n(Z_s)\,ds+M_n(T;t)
\right]\\
&\le \|k\|_\infty\|f\|_\infty\int_t^T e^{-\rho(s-t)}\,ds
+\|f\|_\infty\leq\|f\|_\infty\left(1+\frac{\|k\|_\infty}{\rho}\right)=M.
\end{aligned}
\]

Denote by $P_n$ the random variable inside the expectation in \eqref{evaluation}, i.e.,
\[
P_n:=\int_t^T M_n(s;t)
\big(H_{n-1}+a_nf\big)(Z_s)\,ds
+M_n(T;t)f(Z_T).
\]
By the strong Markov property, for any \(\sigma\in\mathcal T_{t,T}\), we have that
\[
N_\sigma
=\mathbb E_{t,x}[P_n\mid\mathcal F_\sigma]
=M_n(\sigma;t)W_n(Z_\sigma)
+\int_t^\sigma M_n(u;t)\big(H_{n-1}+a_nf\big)(Z_u)\,du.
\]
Hence, \(W_n(Z_s)\) admits a semimartingale version satisfying
\[
dW_n(Z_s)
=\frac{1}{M_n(s;t)}\,dN_s
+\big((\rho+a_n)W_n-(H_{n-1}+a_nf)\big)(Z_s)\,ds.
\]
Applying Itô’s formula, we obtain
\[
\begin{aligned}
d\big(M^b(s;t)W_n(Z_s)\big)=\frac{M^b(s;t)}{M_n(s;t)}\,dN_s-M^b(s;t)
\big(H_{n-1}+a_nf+(b-a_n)W_n\big)(Z_s)\,ds,
\end{aligned}
\]
from which \eqref{evalb} follows.

It remains to show the continuity of $W_n$. For $(t,x)\in E_{T-}$, setting $\sigma=T$ and $b_n=H_{n-1}+a_n(f-W_n)$ in \eqref{eval}, we have that
\[
\begin{aligned}
W_n(t,x)
={}&e^{-\rho(T-t)}
\int_{\mathbb R^d}p(t,x;T,y)f(T,y)\,dy+\int_t^T e^{-\rho(u-t)}
\int_{\mathbb R^d}p(t,x;u,y)b_n(u,y)\,dy\,du.
\end{aligned}
\]
Scheff\'e's lemma implies that the map $(t,x)\mapsto p(t,x;u,\cdot)$ is continuous in \(L^1(\mathbb R^d)\). Then, by applying the dominated convergence theorem, we can show that $W_n$ is continuous on $E_{T-}$. The continuity of $W_n$ at maturity follows directly from \eqref{eval} with \(\sigma=T\). Thus, $S_n=\{W_n-f\le0\}$ is closed. This completes the induction.
\end{proof}

\Needspace{4\baselineskip}The following result establishes the monotonicity of the iteration scheme.

\begin{lemma}\label{mono}
For $n\ge1$,
\[
 W_n\ge W_{n-1},\quad S_n\subseteq S_{n-1},\quad
 H_n\ge H_{n-1},\quad v_n\ge W_n\vee f.
\]
\end{lemma}
\begin{proof}
We show this by induction. Obviously, $W_1\geq W_0$ and $S_1\subset S_0$. By \(k(u)\ge k(0)\delta(u)\), we have
\[
\begin{aligned}
H_1(t,x)=\mathbb E_{t,x}\big[k(\tau_{t,1}-t)f(Z_{\tau_{t,1}})\big]\ge k(0)\mathbb E_{t,x}
\big[\delta(\tau_{t,1}-t)f(Z_{\tau_{t,1}})\big]=k(0)v_1(t,x),
\end{aligned}
\]
Which implies that 
\begin{equation}\label{e1}
\|(H_0-H_1)^+\|_\infty
\le k(0)\|(f-v_1)^+\|_\infty.
\end{equation}
By \eqref{eval} with \(\sigma=\tau:=\tau_{t,1}\) and \eqref{identity} with \(A=S_1\), we obtain
\begin{align}
\notag W_1(z)-v_1(z)
&=\mathbb E_{t,x}\left[
e^{-\rho(\tau-t)}(W_1-f)(Z_\tau)
\right]+K_1\mathbb E_{t,x}\left[
\int_t^\tau e^{-\rho(s-t)}
(f-W_1)(Z_s)\,ds
\right]\\
\notag&\quad+\mathbb E_{t,x}\left[
\int_t^\tau e^{-\rho(s-t)}
\big(H_0-H_1)(Z_s)\,ds
\right]\\
\label{e3} &\le \mathbb E_{t,x}\left[
\int_t^\tau e^{-\rho(s-t)}
(H_0-H_1)(Z_s)\,ds
\right],
\end{align}
where the inequality follows from
\[
(W_1-f)(Z_\tau)\le0,\qquad
(f-W_1)(Z_s)<0,\quad t\le s<\tau.
\]
Since \(v_1=f\) on \(S_1\) and \(W_1>f\) outside \(S_1\), it follows that
\begin{equation}\label{e2}
\|(f-v_1)^+\|_\infty\le\|(W_1-v_1)^+\|_\infty\le\frac{1-e^{-\rho T}}{\rho}
\|(H_0-H_1)^+\|_\infty\le
\frac{k(0)}{\rho}(1-e^{-\rho T})\|(f-v_1)^+\|_\infty.
\end{equation}
By \eqref{kernel}, $\frac{k(0)}{\rho}(1-e^{-\rho T})\leq 1$. Hence, \(v_1\ge f\). Equations \eqref{e1} and \eqref{e2} further imply $H_1\ge H_0$ and $v_1\geq W_1$.

Now suppose the result holds for $m\leq n-1$ and consider $m=n$. First, we show $W_n\ge W_{n-1}$ and thus $S_n\subseteq S_{n-1}$.
By \eqref{evalb} with $(n,b,\sigma)$ replaced by $(n-1,a_n,T)$, we have
\begin{align*}
 W_{n-1}(z)
 &=\E_{t,x}\!\bigg[M_n(T;t)f(Z_T)+\int_t^T M_n(s;t)\big(H_{n-2}+a_{n-1}f+(a_n-a_{n-1})W_{n-1}\big)(Z_s)\dd s\bigg].
 \end{align*}
 This, together with \eqref{evaluation}, implies that
\begin{align*}
 W_n-W_{n-1}
 &=\E_{t,x}\!\left[\int_t^T M_n(s;t)\big\{
 H_{n-1}-H_{n-2}+(a_n-a_{n-1})(f-W_{n-1})\big\}(Z_s)\dd s\right].
\end{align*}
By the induction hypothesis, $H_{n-1}\geq H_{n-2}$. Moreover, $a_n=K_n\ge a_{n-1}$ on $S_{n-1}=\{f-W_{n-1}\ge0\}$, and $a_n=0\le a_{n-1}$ on $\{f-W_{n-1}<0\}$. Therefore, $W_n\ge W_{n-1}$.

Next, we show $H_n\ge H_{n-1}$ and $v_n\ge W_n\vee f$. Using an argument similar to that for \eqref{e3}, we can show that
\begin{equation*}
 W_n(z)-v_n(z)\le\E_{t,x}\!\left[\int_t^{\tau_{t,n}}e^{-\rho(s-t)}
                       (H_{n-1}-H_n)(Z_s)\dd s\right].
\end{equation*}
As $v_n=f$ on $S_n$ and $f<W_n$ outside $S_n$, 
\[
d_n:=\norm{(f-v_n)^+}\le\norm{(W_n-v_n)^+}
      \le \left(\int_0^T e^{-\rho s}\dd s\right)\norm{(H_{n-1}-H_n)^+}.
\]
Let $\eta=\tau_{t,n-1}$. We have $\tau_{t,n}=\tau_{\eta,S_n}$. By \eqref{kernel},
\begin{align*}
 H_n(z)&\ge\E_{t,x}[k(\eta-t)\delta(\tau_{t,n}-\eta)f(Z_{\tau_{t,n}})]=\E_{t,x}[k(\eta-t)v_n(Z_\eta)]
       \ge H_{n-1}(z)-\norm{k}d_n .
\end{align*}
Hence,
$$d_n\leq\norm{(W_n-v_n)^+}\leq\left(\int_0^T e^{-\rho s}\dd s\right)\norm{(H_{n-1}-H_n)^+}\leq \left(\norm k\int_0^T e^{-\rho s}\dd s\right) d_n.$$
By \eqref{kernel}, we have $d_n=0$ and thus $v_n\ge f$, $v_n\geq W_n$ and $H_n\ge H_{n-1}$.
\end{proof}

\begin{lemma}\label{policycomparison}
Let $A,B\in\cA$ satisfy $A\supseteq B$ and $v_B\ge f$.
Then $v_B\ge v_A$. In particular, $v_n\ge v_{n-1}$
for every $n\ge1$.
\end{lemma}

\begin{proof}
Fix $(t,x)\in E_T$. By decreasing impatience
and the strong Markov property,
\begin{align*}
v_B(t,x)
&=\E_{t,x}[\delta(\tau_{t,B}-t)f(Z_{\tau_{t,B}})]\ge\E_{t,x}[\delta(\tau_{t,A}-t)
\delta(\tau_{t,B}-\tau_{t,A})f(Z_{\tau_{t,B}})]\\
&=\E_{t,x}[\delta(\tau_{t,A}-t)v_B(Z_{\tau_{t,A}})]\ge\E_{t,x}[\delta(\tau_{t,A}-t)f(Z_{\tau_{t,A}})]=v_A(t,x).
\end{align*}
\end{proof}

\Needspace{4\baselineskip}
The next result establishes the convergence of the ICPI scheme.
\begin{lemma}\label{nested}
Let $W=\sup_n W_n$ and $S=\bigcap_n S_n$. Then $W$ is lower semicontinuous, $S$ is closed, and
\[
 f\le W=v_S,\qquad S=\{W=f\},\qquad
 \tau_{t,n}\uparrow\tau_{t,S},\qquad v_n\uparrow v_S,\qquad H_n\uparrow H_S.
\]
\end{lemma}
\begin{proof}
Lower semicontinuity of $W$ follows from Lemma~\ref{linear}. The monotonicity of $W_n$ and $S_n$ gives $S=\{W\le f\}$ and $\tau^\infty:=\lim_{n\to\infty}\tau_{t,n}\le\tau_{t,S}$. For fixed $j$, $Z_{\tau_{t,n}}\in S_j$ whenever $n\ge j$. By path continuity and closedness, $Z_{\tau^\infty}\in S_j$ for every $j$. Consequently, $Z_{\tau^\infty}\in\bigcap_j S_j=S$. Hence, $\tau_{t,S}\le\tau^\infty$ and thus $\tau_{t,n}\uparrow\tau_{t,S}$. By the dominated convergence theorem,
\[
\begin{aligned}
H_n(z)\uparrow\mathbb E_{t,x}\left[
k(\tau_{t,S}-t)f(Z_{\tau_{t,S}})
\right]=H_S(z),\qquad v_n(z)
\uparrow\mathbb E_{t,x}\left[
\delta(\tau_{t,S}-t)f(Z_{\tau_{t,S}})
\right]=v_S(z).
\end{aligned}
\]

To prove $W\ge f$, let $\bar W_n$ be defined as in
\eqref{evaluation} with $a_n$ replaced by the constant rate
$K_n$ and $H_{n-1}$ left unchanged, i.e.,
\[
\begin{aligned}
\bar W_n(t,x):=\E_{t,x}\bigg[
\int_t^T e^{-(\rho+K_n)(s-t)}
\big(H_{n-1}+K_nf\big)(Z_s)\,ds+e^{-(\rho+K_n)(T-t)}f(Z_T)\bigg].
\end{aligned}
\]
By \eqref{evalb} with $b=K_n$ and $\sigma=T$,
\[
 W_n-\bar W_n
 =\E_{t,x}\!\left[\int_t^T e^{-(\rho+K_n)(s-t)}
     (a_n-K_n)(f-W_n)(Z_s)\dd s\right]\ge0,
\]
where the inequality follows from the fact that $a_n=K_n$ on $S_{n-1}$ and $W_n\ge W_{n-1}>f$ outside $S_{n-1}$. Let $\theta_n:=(t+\mathcal E/K_n)\wedge T$ with $\mathcal E$ being the independent unit exponential from Remark~\ref{rmktimes}. Then
\begin{equation*}
 W_n(z)\ge\bar W_n(z)\ge
 \E_{t,x}[e^{-\rho(\theta_n-t)}f(Z_{\theta_n})]\longrightarrow f(z).
\end{equation*}
Hence $W\ge f$ and $S=\{W=f\}$.

As $W_n(z)\le v_n(z)$, we have $W(z)\leq v_S(z)$. It remains to show $W(z)\geq v_S(z)$. Fix $m\ge1$ and take $n\ge m$. Applying \eqref{eval} to \(W_{n+1}\) with \(\sigma=\tau_{t,n}\), we obtain
\[
\begin{aligned}
W_{n+1}(z)
&=\mathbb E_{t,x}\Bigg[e^{-\rho(\tau_{t,n}-t)}
W_{n+1}(Z_{\tau_{t,n}})+\int_t^{\tau_{t,n}}e^{-\rho(s-t)}
\big\{H_n+a_{n+1}(f-W_{n+1})\big\}(Z_s)\,ds
\Bigg]\\
&\ge\E_{t,x}\!\left[e^{-\rho(\tau_{t,n}-t)}W_m(Z_{\tau_{t,n}})
                      +\int_t^{\tau_{t,n}} e^{-\rho(s-t)}H_n(Z_s)\dd s\right].
\end{aligned}
\]
Notice that
\[
 \one_{\{s<\tau_{t,n}\}}H_n(Z_s)\longrightarrow\one_{\{s<\tau_{t,S}\}}H_S(Z_s).
\]
As a result,
\[
\begin{aligned}
W(z)\ge\E_{t,x}\!\left[e^{-\rho(\tau_{t,S}-t)}W_m(Z_{\tau_{t,S}})
                      +\int_t^{\tau_{t,S}} e^{-\rho(s-t)}H_S(Z_s)\dd s\right].
\end{aligned}
\]
Letting $m\to\infty$ and noting that $W=f$ on $S$, we obtain
\[
 W(z)\ge\E_{t,x}\!\left[e^{-\rho(\tau_{t,S}-t)}f(Z_{\tau_{t,S}})+
            \int_t^{\tau_{t,S}} e^{-\rho(s-t)}H_S(Z_s)\dd s\right]=v_S(z),
\]
where the equality follows from Lemma~\ref{policy}.
\end{proof}

Now we consider the loss from a change of stopping region. Set
\[
q_n:=a_n(W_n-f)^+,\qquad
 \mathcal R q_n(z):=\E_{t,x}\!\int_t^T e^{-\rho(s-t)} q_n(Z_s)\dd s ,
\]

\begin{lemma}\label{basicloss}
If $\sum_n K_n^{-1}=\infty$, then $\liminf_n\mathcal R q_n(z)=0$ for every $z\in E_T$.
\end{lemma}
\begin{proof}
We have
\[
q_n=a_n(W_n-f)^+
=K_n\mathbf 1_{S_{n-1}}(W_n-f)^+\leq K_n\mathbf 1_{S_{n-1}} (W_n-W_{n-1})^+\leq K_n(W_n-W_{n-1}).
\]
Recall $M$ from Lemma \ref{linear}. We obtain
\begin{equation*}
 \sum_{n=1}^N K_n^{-1}\mathcal R q_n(z)\leq\mathbb E_{t,x}\left[\int_t^T e^{-\rho(s-t)}W_N(Z_s)\,ds\right]\le M\int_t^T e^{-\rho(s-t)}\,ds\le\frac{M}{\rho}.
\end{equation*}
Suppose $\liminf_{n\to\infty}\mathcal Rq_n(z)>0$. Then there exists \(c>0\) such that $\mathcal Rq_n(z)\ge c$ for $n$ large enough, which would imply $\sum_{n=1}^\infty K_n^{-1}\mathcal R q_n(z)=\infty$, a contradiction.
\end{proof}

\begin{lemma}\label{snelllemma}
If $\liminf_n\mathcal R q_n(z)=0$ for every $z\in E_T$, then for any $\sigma\in\cT_{t,T}$,
\begin{equation}\label{super}
 W(z)\ge\E_{t,x}\!\left[e^{-\rho(\sigma-t)}W(Z_\sigma)
                   +\int_t^\sigma e^{-\rho(s-t)}H_S(Z_s)\dd s\right]
 .
\end{equation}
\end{lemma}
\begin{proof}
Choose $n_j$ with $\mathcal R q_{n_j}(z)\to0$. By \eqref{eval},
\[
 W_{n_j}(z)\ge\E_{t,x}\!\left[e^{-\rho(\sigma-t)}W_{n_j}(Z_\sigma)
   +\int_t^\sigma e^{-\rho(s-t)}H_{n_j-1}(Z_s)\dd s\right]-\mathcal R q_{n_j}(z).
\]
Letting $j\to\infty$ gives \eqref{super}.
\end{proof}

\begin{remark}
More precisely, under the assumption of Lemma~\ref{snelllemma}, we have that
\begin{equation*}
 W(z)=v_S(z)=\sup_{\sigma\in\cT_{t,T}}\E_{t,x}\!\left[e^{-\rho(\sigma-t)}f(Z_\sigma)
                   +\int_t^\sigma e^{-\rho(s-t)}H_S(Z_s)\dd s\right].
\end{equation*}
Indeed, by Lemma~\ref{nested}, $W\ge f$. Then from \eqref{super},
\[
\begin{aligned}
W(z)\geq\mathbb E_{t,x}\left[
e^{-\rho(\sigma-t)}f(Z_\sigma)
+\int_t^\sigma e^{-\rho(s-t)}H_S(Z_s)\,ds
\right].
\end{aligned}
\]
Taking the supremum over all \(\sigma\in\mathcal T_{t,T}\), we obtain
\begin{align*}
W(z)&\geq\sup_{\sigma\in\mathcal T_{t,T}}
\mathbb E_{t,x}\left[
e^{-\rho(\sigma-t)}f(Z_\sigma)
+\int_t^\sigma e^{-\rho(s-t)}H_S(Z_s)\,ds
\right]\\
&\geq\mathbb E_{t,x}\left[
e^{-\rho(\tau_{t,S}-t)}f(Z_{\tau_{t,S}})
+\int_t^{\tau_{t,S}}e^{-\rho(s-t)}H_S(Z_s)\,ds
\right]=v_S(z)=W(z),
\end{align*}
where the last equality follow from Lemmas~\ref{policy}.
\end{remark}

\begin{lemma}\label{delayedhits}
Let $A\in\cA$. For $z=(t,x)\in E_{T-}$,
\begin{equation*}
 J(t,x;\tau_{t+h,A})
 =\E_{t,x}\!\left[e^{-\rho h}v_A(Z_{t+h})
 +\int_t^{t+h}e^{-\rho(s-t)}H_A(Z_s)\dd s\right]+o(h).
\end{equation*}
\end{lemma}
\begin{proof}
Applying
\eqref{res} with $u=\tau_{t+h,A}-t$ and $b=h$, and
using the Markov property of $X$, we obtain
\begin{align}\label{e4}
 J(t,x;\tau_{t+h,A})=\E_{t,x}\!\left[e^{-\rho h}v_A(Z_{t+h})\right]+\E_{t,x}\!\left[\int_t^{t+h}e^{-\rho(s-t)}
 k(\tau_{t+h,A}-s)f(Z_{\tau_{t+h,A}})\dd s\right].
\end{align}
Notice that
\begin{align}\label{e5}
 \E_{t,x}\!\left[\int_t^{t+h}e^{-\rho(s-t)}
 H_A(Z_s)\dd s\right]=\E_{t,x}\!\left[\int_t^{t+h}e^{-\rho(s-t)}
 k(\tau_{s,A}-s)f(Z_{\tau_{s,A}})\dd s\right].
\end{align}
We have that
\begin{align}
\notag&\frac{1}{h}
 \E_{t,x}\!\bigg[\int_t^{t+h}e^{-\rho(s-t)}
 \Big(k(\tau_{t+h,A}-s)f(Z_{\tau_{t+h,A}})-k(\tau_{s,A}-s)f(Z_{\tau_{s,A}})\Big)\dd s
 \bigg]\\
 \label{e6}&=\E_{t,x}\!\bigg[\int_0^1 e^{-\rho hr}
 \Big(k(\tau_{t+h,A}-t-hr)f(Z_{\tau_{t+h,A}})-k(\tau_{t+hr,A}-t-hr)f(Z_{\tau_{t+hr,A}})\Big)
 \dd r\bigg].
\end{align}
For each $r\in(0,1]$, we have
\[
\lim_{h\downarrow 0}\tau_{t+hr,A}=\lim_{h\downarrow 0}\tau_{t+h,A}=\inf\{u\in(t,T]:Z_u\in A\}.
\]
Then, letting $h\to 0$ in \eqref{e6} and combining the result with \eqref{e4} and \eqref{e5}, we obtain the desired result.
\end{proof}

\begin{proof}[\bf Proof of Theorem \ref{direct}]
Lemmas \ref{mono} and \ref{nested} establish the monotonicity and convergence of the algorithm. It remains to show that $S$ is an equilibrium under the assumption $\sum_n K_n^{-1}=\infty$.
Since $v_S\geq f$, the first condition in \eqref{weak}
is satisfied. Now fix $(t,x)\in S\cap E_{T-}$. By
Lemma~\ref{delayedhits} and \eqref{super} with $\sigma=t+h$,
we have
\begin{align*}
 J(t,x;\tau_{t+h,S})
 &=\E_{t,x}\!\left[e^{-\rho h}v_S(Z_{t+h})
 +\int_t^{t+h}e^{-\rho(s-t)}H_S(Z_s)\dd s\right]+o(h)\\
 &\leq W(t,x)+o(h)=J(t,x;\tau_{t,S})+o(h).
\end{align*}
Therefore,
\[
 \limsup_{h\downarrow0}
 \frac{J(t,x;\tau_{t+h,S})-J(t,x;\tau_{t,S})}{h}
 \leq0.
\]
\end{proof}

\needspace{6\baselineskip}

\begingroup\small
\begin{thebibliography}{99}
\setlength{\itemsep}{4pt}\setlength{\parsep}{0pt}
\bibitem{BWZstab} E. Bayraktar, Z. Wang and Z. Zhou.
Short communication: Stability of time-inconsistent stopping for one-dimensional diffusions.
\emph{SIAM Journal on Financial Mathematics} 13 (2022), SC123--SC135.
\doi{10.1137/22M1510005}.

\bibitem{BWZ} E. Bayraktar, Z. Wang and Z. Zhou.
Equilibria of time-inconsistent stopping for one-dimensional diffusion processes.
\emph{Mathematical Finance} 33 (2023), 797--841.
\doi{10.1111/mafi.12385}. \arx{2201.07659}.

\bibitem{BWZtree} E. Bayraktar, Z. Wang and Z. Zhou.
Binomial-tree approximation for time-inconsistent stopping.
\emph{SIAM Journal on Financial Mathematics} 16 (2025), 200--220.
\doi{10.1137/24M163668X}. \arx{2402.01482}.

\bibitem{BZZ}
E. Bayraktar, J. Zhang and Z. Zhou.
Equilibrium concepts for time-inconsistent stopping problems in continuous time.
\emph{Mathematical Finance} 31 (2021), 508--530.
\doi{10.1111/mafi.12293}.

\bibitem{BCL} A. Bodnariu, S. Christensen and K. Lindensj\"o.
Local time pushed mixed equilibrium strategies for time-inconsistent stopping problems.
\emph{SIAM Journal on Control and Optimization} 62 (2024), 1261--1290.
\doi{10.1137/22M1506651}.

\bibitem{CHXZ}
Z.-Q. Chen, E. Hu, L. Xie and X. Zhang.
Heat kernels for non-symmetric diffusion operators with jumps.
\emph{Journal of Differential Equations} 263 (2017), 6576--6634.
\doi{10.1016/j.jde.2017.07.023}.


\bibitem{CL18} S. Christensen and K. Lindensj\"o.
On finding equilibrium stopping times for time-inconsistent Markovian problems.
\emph{SIAM Journal on Control and Optimization} 56 (2018), 4228--4255.
\doi{10.1137/17M1153029}.

\bibitem{CL20} S. Christensen and K. Lindensj\"o.
On time-inconsistent stopping problems and mixed strategy stopping times.
\emph{Stochastic Processes and their Applications} 130 (2020), 2886--2917.
\doi{10.1016/j.spa.2019.08.010}.


\bibitem{DZ} Y. Dong and H. Zheng.
Extended HJB equation for mean-variance stopping problem: Vanishing regularization method.
Preprint (2025). \arx{2510.24128}.

\bibitem{HNH} Y.-J. Huang and A. Nguyen-Huu.
Time-consistent stopping under decreasing impatience.
\emph{Finance and Stochastics} 22 (2018), 69--95.
\doi{10.1007/s00780-017-0350-6}.


\bibitem{HZ19}
Y.-J. Huang and Z. Zhou.
The optimal equilibrium for time-inconsistent stopping problems---the discrete-time case.
\emph{SIAM Journal on Control and Optimization} 57 (2019), 590--609.
\doi{10.1137/17M1139187}.

\bibitem{HZ20} Y.-J. Huang and Z. Zhou.
Optimal equilibria for time-inconsistent stopping problems in continuous time.
\emph{Mathematical Finance} 30 (2020), 1103--1134.
\doi{10.1111/mafi.12229}.


\bibitem{LuoYu} X. Luo and X. Yu.
Local $W^{2,1}_p$ convergence of penalization for time-inconsistent stopping problems.
Preprint (2026). \arx{2610.06997}.

\bibitem{Student}
Christopher Morton,
\emph{Solving Optimal Stopping Problems with Reinforcement Learning},
Master's thesis, The University of Sydney, 
Sydney, Australia, 2026 (unpublished, not publicly available).

\bibitem{TWZ} K. S. Tan, W. Wei and X. Y. Zhou.
Failure of smooth pasting principle and nonexistence of equilibrium stopping rules under time-inconsistency.
\emph{SIAM Journal on Control and Optimization} 59 (2021), 4136--4154. \doi{10.1137/19M1291339}.


\bibitem{WZ} Z. Wang and Z. Zhou.
Increasing-cap policy iteration for multidimensional optimal stopping.
Preprint (2026). \arx{2612.36162}.

\bibitem{YY} X. Yu and F. Yuan.
Time-inconsistent mean-field stopping problems: A regularised equilibrium approach.
\emph{Finance and Stochastics} 30 (2026), 179--236.
\doi{10.1007/s00780-025-00581-5}. \arx{2311.00381}.

\bibitem{Zhou24} Z. Zhou.
Almost strong equilibria for time-inconsistent stopping problems under finite horizon in continuous time.
\emph{Mathematical Finance} 34 (2024), 1089--1122.
\doi{10.1111/mafi.12428}.

\end{thebibliography}
\endgroup
\end{document}